\documentclass[reqno]{amsart}

\usepackage{amssymb}
\usepackage{graphicx}
\usepackage{amscd}
\usepackage[pagebackref]{hyperref}
\usepackage{color}
\usepackage{tabularx}
\usepackage[table]{xcolor}
\usepackage{float}
\usepackage{graphics,amsmath,amssymb}
\usepackage{amsthm}
\usepackage{amsfonts}
\usepackage{latexsym}
\usepackage{epsf}
\usepackage{xifthen}
\usepackage{mathrsfs}
\usepackage{dsfont}
\usepackage{makecell}
\usepackage{subfig}
\usepackage{amsmath}
\usepackage{listings}
\usepackage{etoolbox}
\usepackage{fancyhdr}
\usepackage{pdflscape}
\usepackage[title,toc,titletoc]{appendix}
\usepackage{enumitem}
\usepackage[noadjust]{cite}
\usepackage{tikz}
\usetikzlibrary{automata,positioning,arrows}
\usepackage{young}
\usepackage[object=vectorian]{pgfornament} 
\usepackage{lipsum,tikz}
\usepackage{multirow}
\usepackage[OT2,T1]{fontenc}
\usepackage{mathtools}
\usepackage{ytableau}

\hypersetup{
	colorlinks=true, 
	linktoc=all, 
	linkcolor=blue} 

\numberwithin{equation}{section}

\theoremstyle{theorem}
\newtheorem{theorem}{Theorem}[section]
\newtheorem*{theorem*}{Theorem}

\newtheorem{corollary}[theorem]{Corollary}
\newtheorem{lemma}[theorem]{Lemma}

\newtheorem{innercustomgeneric}{\customgenericname}
\providecommand{\customgenericname}{}
\newcommand{\newcustomtheorem}[2]{%
	\newenvironment{#1}[1]
	{%
		\renewcommand\customgenericname{#2}%
		\renewcommand\theinnercustomgeneric{##1}%
		\innercustomgeneric
	}
	{\endinnercustomgeneric}
}
\newcustomtheorem{ctheorem}{Theorem}
\newcustomtheorem{clemma}{Lemma}

\theoremstyle{definition}

\newtheorem*{example*}{Example}
\newtheorem*{examples*}{Examples}

\newtheorem*{remark*}{Remark}
\newtheorem*{remarks*}{Remarks}
\newtheorem*{note*}{Note}

\newtheoremstyle{named}{}{}{\itshape}{}{\bfseries}{.}{.5em}{#1\thmnote{ #3}}
\theoremstyle{named}

\DeclareMathAlphabet{\mydutchcal}{U}{dutchcal}{m}{n}

\newcommand{\dcT}{\mydutchcal{T}}

\newcommand{\LHS}{\operatorname{LHS}}
\newcommand{\RHS}{\operatorname{RHS}}

\newcommand{\len}{\mathsf{len}}
\newcommand{\tres}{\mathsf{tres}}

\title[Alder-type conjecture of Andrews]{Proof of an Alder-type partition conjecture of Andrews}

\author[S. Chern]{Shane Chern}
\address{Fakult\"at f\"ur Mathematik, Universit\"at Wien, Oskar-Morgenstern-Platz 1, Wien 1090, Austria}
\email{chenxiaohang92@gmail.com, xiaohangc92@univie.ac.at}

\author[W. Shi]{Wenle Shi}
\address[W. Shi]{School of Mathematical Sciences, Dalian University of Technology, Dalian 116024, P.R. China}
\email{shi-wenle@hotmail.com}

\date{}



\begin{document}
	
\sloppy

\begin{abstract}
	Let $q_d^*(n)$ denote the number of partitions of $n$ into parts differing by at least $d$ with no pair of consecutive multiples of $d$, and let $Q_d^*(n)$ denote the number of partitions of $n$ into parts congruent to $\pm 1$ or $\pm(d+2)$ modulo $4d$. Andrews conjectured that $q_d^*(n)\ge Q_d^*(n)$ for all $d\ge 2$ and $n\ge 0$. Jameson and Lemke Oliver established this inequality for each fixed $d\ge 4$ and sufficiently large $n$. In this paper, we completely resolve the conjecture of Andrews.
\end{abstract}

\maketitle

\section{Introduction}

A \emph{partition} $\lambda$ of a natural number $n$ is a nonincreasing sequence of positive integers, known as \emph{parts} in $\lambda$, such that their sum equals $n$. The \emph{size} of $\lambda$, denoted by $|\lambda|$, is the sum of all its parts, and the \emph{length}, denoted by $\len(\lambda)$, is the number of parts.

One of the most prominent results on this combinatorial object is Schur's theorem~\cite{Sch1926}, stating that the number of $3$-distinct partitions of $n$ with no pair of consecutive multiples of $3$ occurring equals the number of partitions of $n$ into parts congruent to $\pm 1$ modulo $6$, where we call a partition \emph{$d$-distinct} if its parts differ by at least $d$. A mod-$8$ analogue of Schur's theorem was discovered independently by G\"ollnitz~\cite{Gol1967} and Gordon~\cite{Gor1965}. It says that the number of $2$-distinct partitions of $n$ containing no pair of consecutive multiples of $2$ equals the number of partitions of $n$ into parts congruent to $\pm 1$ or $4$ modulo $8$.

Instead of sticking to such partition identities, Alder~\cite{Ald1948}, inspired by earlier work of Lehmer~\cite{Leh1946}, established a generic nonexistence result that, for each fixed $d\ge 3$, there is no set of positive integers such that the number of partitions of $n$ into parts from it equals the number of $d$-distinct partitions of $n$ for all $n$. In addition, denoting by $q_d(n)$ the number of $d$-distinct partitions of $n$ and by $Q_d(n)$ the number of partitions of $n$ into parts congruent to $\pm 1$ modulo $d+3$, Alder~\cite{Ald1956} turned to conjecture the following partition \emph{inequality}:
\begin{align*}
	q_d(n) \ge Q_d(n),
\end{align*}
for all $d\ge 1$ and $n\ge 0$. The first progress on this conjecture was made by Andrews~\cite{And1971}, who confirmed it in the affirmative when $d$ is one less than a power of $2$. Yee~\cite{Yee2004,Yee2008}, using an injective method, then proved Alder's conjecture for all but a finite number of $d$. Finally, Alfes, Jameson, and Lemke Oliver~\cite{AJLO2011} landed the last blow by a delicate asymptotic analysis. In recent years, there have also been a handful of variants of Alder-type partition inequalities~\cite{ADMS2023,CKK2024,DKST2021,IT2023,KP2020}, mostly concerning $d$-distinct partitions with all parts exceeding a certain fixed size.

To accommodate the extra condition on the $2$- and $3$-distinct partitions in the G\"ollnitz--Gordon and Schur theorems, Andrews~\cite{And2009}, at the Conference in Number Theory at Carleton University in Ottawa in 2009, proposed a conjectural Alder-type inequality:
\begin{align*}
	q_d^*(n)\ge Q_d^*(n),
\end{align*}
for all $d\ge 2$ and $n\ge 0$, where $q_d^*(n)$ is the number of $d$-distinct partitions of $n$ with no pair of consecutive multiples of $d$ and $Q_d^*(n)$ is the number of partitions of $n$ into parts congruent to $\pm 1$ or $\pm (d+2)$ modulo $4d$. This conjecture was never formally published by Andrews himself; instead, Jameson and Lemke Oliver recorded it in a short note~\cite[p.~1151]{JLO2010} and gave a partial proof in an asymptotic sense for sufficiently large $n$ when $d$ is fixed.

The objective of this paper is to provide a full resolution to the conjecture of Andrews.

\begin{theorem}\label{th:Andrews}
	For $d\ge 2$ and $n\ge 0$,
	\begin{align}\label{eq:Andrews}
		q_d^*(n)\ge Q_d^*(n).
	\end{align}
\end{theorem}

It is clear from the theorems of G\"ollnitz--Gordon and Schur that the inequality in \eqref{eq:Andrews} is in fact an equality when $d=2$ and $3$.

Hence, we assume $d\ge 4$ throughout the paper.

For two series $A(q)$ and $B(q)$ with real coefficients, write $A(q)\succeq B(q)$, or equivalently $B(q) \preceq A(q)$, if all coefficients in $A(q)-B(q)$ are nonnegative. Define
\begin{align*}
	F_d(q) := \sum_{n\ge 0} q_d^*(n) q^n, \qquad\qquad G_d(q) := \sum_{n\ge 0} Q_d^*(n) q^n.
\end{align*}
Then \eqref{eq:Andrews} is equivalent to
\begin{align}\label{eq:Andrews-seires}
	F_d(q) \succeq G_d(q).
\end{align}
In this work, our main focus is the above \emph{series} inequality.

\section{A lower bound for $F_d(q)$}

Our starting point is the following auxiliary partition set. Let $\dcT_d$ denote the set of $d$-distinct partitions with all parts congruent to $1$, $2$, or $3$ modulo $d$, and with no two parts congruent to $3$ modulo $d$ differing by exactly $d$. We further introduce the statistic $\tres(\lambda)$ to count the number of parts congruent to $3$ modulo $d$ in the partition $\lambda\in \dcT_d$. Define
\begin{align*}
	T_d(t,q) := \sum_{\lambda\in \dcT_d} t^{\len(\lambda)+\tres(\lambda)}q^{|\lambda|}.
\end{align*}

In the first lemma, we will see that $F_d(q)$ can be bounded from below in terms of $T_d(t,q)$.

\begin{lemma}
	For $d\ge 4$,
	\begin{align}\label{eq:F-T}
		F_d(q) \succeq T_d(1,q) + \frac{q^4+q^5+\cdots+q^d}{1-q^d} T_d(q^d,q).
	\end{align}
\end{lemma}

\begin{proof}
	Every partition in $\dcT_d$ is counted by $F_d(q)$, and hence we get the term $T_d(1,q)$ in \eqref{eq:F-T}. Next, suppose we are given an arbitrary partition $\lambda=(\lambda_1,\ldots,\lambda_l) \in \dcT_d$ and an arbitrary positive integer $s$ that is not congruent to $1$, $2$, and $3$ modulo $d$. We first subtract $(l-i)d$ from the part $\lambda_i$ in $\lambda$ for each $1\le i\le l$ to get a partition $\lambda'$. Then we insert $s$ into $\lambda'$ and resort the $l+1$ numbers in nonincreasing order to get a second partition $\lambda''$. Finally, in $\lambda''=(\lambda''_1,\ldots,\lambda''_{l+1})$, we add $(l+1-i)d$ to $\lambda''_i$ for each $i$ with $1\le i\le l+1$ to get the final partition $\lambda'''$. This process is injective. Also, the resulting partition $\lambda'''$ is counted by $F_d(q)$ but is not in $\dcT_d$. The total contribution of such partitions is
	\begin{align*}
		\sum_{\lambda\in \dcT_d} \sum_{\substack{s\ge 1\\s\not\equiv 1,2,3 \bmod{d}}} q^{|\lambda|-d \binom{\len(\lambda)}{2}}\cdot q^s\cdot q^{d \binom{\len(\lambda)+1}{2}} = \frac{q^4+\cdots+q^d}{1-q^d} \sum_{\lambda\in \dcT_d} q^{|\lambda| + d\, \len(\lambda)}.
	\end{align*}
	Therefore,
	\begin{align*}
		F_d(q) \succeq T_d(1,q) + \frac{q^4+\cdots+q^d}{1-q^d} \sum_{\lambda\in \dcT_d} q^{|\lambda| + d\, \len(\lambda)}.
	\end{align*}
	Finally, we observe that for every $\lambda\in \dcT_d$,
	\begin{align*}
		\frac{q^{d\, \len(\lambda)}}{1-q^d} - \frac{q^{d(\len(\lambda)+\tres(\lambda))}}{1-q^d} = \frac{q^{d\, \len(\lambda)}(1-q^{d\, \tres(\lambda)})}{1-q^d}
	\end{align*}
	is always a polynomial with nonnegative coefficients. Thus,
	\begin{align*}
		\frac{q^4+\cdots+q^d}{1-q^d} \sum_{\lambda\in \dcT_d} q^{|\lambda| + d\, \len(\lambda)}\succeq \frac{q^4+\cdots+q^d}{1-q^d} \sum_{\lambda\in \dcT_d} q^{|\lambda| + d(\len(\lambda)+\tres(\lambda))},
	\end{align*}
	thereby establishing \eqref{eq:F-T}.
\end{proof}

Define the conventional \emph{$q$-Pochhammer symbols} for $n\in \mathbb{Z}$:
\begin{align*}
	(a;q)_\infty := \prod_{k\ge 0} (1-aq^k),\qquad\qquad (a;q)_n := \frac{(a;q)_\infty}{(aq^n;q)_\infty}.
\end{align*}
Next, we derive a closed expression for $T_d(t,q)$.

\begin{lemma}
	For $d\ge 4$,
	\begin{align}\label{eq:P}
		T_d(t,q) = (-tq;q^d)_\infty (-tq^2;q^d)_\infty.
	\end{align}
\end{lemma}

\begin{proof}
	Fix a partition $\lambda=(\lambda_1,\ldots,\lambda_l) \in \dcT_d$ with $i$, $j$, and $k$ parts congruent to $1$, $2$, and $3$, respectively, so that $l=i+j+k$. We again subtract $(l-m)d$ from the part $\lambda_m$ in $\lambda$ for each $1\le m\le l$ to get a partition $\lambda'$. This process is injective. In $\lambda'$, the parts are still congruent to $1$, $2$, or $3$ modulo $d$. In addition, the parts congruent to $1$ or $2$ modulo $d$ may repeat, while the parts congruent to $3$ modulo $d$ are pairwise distinct; the latter claim follows from the condition that in the original partition $\lambda$, no two parts congruent to $3$ modulo $d$ differ by exactly $d$. Now,
	\begin{align*}
		T_d(t,q) = \sum_{\lambda\in \dcT_d} t^{\len(\lambda)+\tres(\lambda)}q^{|\lambda|} = \sum_{i,j,k\ge 0} \frac{t^iq^i}{(q^d;q^d)_i} \cdot \frac{t^jq^{2j}}{(q^d;q^d)_j} \cdot \frac{t^{2k}q^{3k+d\binom{k}{2}}}{(q^d;q^d)_k}\cdot q^{d \binom{i+j+k}{2}},
	\end{align*}
	so that
	\begin{align*}
		T_d(t,q) = \sum_{i,j,k\ge 0} \frac{t^{i+j+2k}q^{d \binom{i}{2}+d \binom{j}{2}+2d \binom{k}{2}+d(ij+jk+ki)+i+2j+3k}}{(q^d;q^d)_i (q^d;q^d)_j (q^d;q^d)_k}.
	\end{align*}
	Singling out the sum over $i$ gives
	\begin{align*}
		T_d(t,q) = \sum_{j,k\ge 0} \frac{t^{j+2k}q^{d\binom{k}{2}+d\binom{j+k}{2}+2j+3k}}{(q^d;q^d)_j (q^d;q^d)_k} \sum_{i\ge 0} \frac{t^i q^{d\binom{i}{2}+(dj+dk+1)i}}{(q^d;q^d)_i}.
	\end{align*}
	We then apply Euler's second $q$-exponential sum~\cite[eq.~(II.2)]{GR2004}:
	\begin{align*}
		\sum_{n\ge 0} \frac{z^n q^{\binom{n}{2}}}{(q;q)_n} = (-z;q)_\infty.
	\end{align*}
	Thus,
	\begin{align*}
		T_d(t,q) &= \sum_{j,k\ge 0} \frac{t^{j+2k}q^{d\binom{k}{2}+d\binom{j+k}{2}+2j+3k}}{(q^d;q^d)_j (q^d;q^d)_k} (-tq^{dj+dk+1};q^d)_\infty\\
		&= (-tq;q^d)_\infty \sum_{j,k\ge 0} \frac{t^{j+2k}q^{d\binom{k}{2}+d\binom{j+k}{2}+2j+3k}}{(q^d;q^d)_j (q^d;q^d)_k (-tq;q^d)_{j+k}}.
	\end{align*}
	Making the substitution $m:=j+k$, we have
	\begin{align*}
		T_d(t,q) &= (-tq;q^d)_\infty \sum_{m\ge 0}\sum_{k=0}^m \frac{t^{k+m}q^{d\binom{k}{2}+d\binom{m}{2}+k+2m}}{(q^d;q^d)_{m-k} (q^d;q^d)_k (-tq;q^d)_{m}}\\
		&= (-tq;q^d)_\infty \sum_{m\ge 0} \frac{t^{m}q^{d\binom{m}{2}+2m}}{(q^d;q^d)_{m} (-tq;q^d)_{m}} \sum_{k\ge 0} \frac{(-t)^k q^{(dm+1)k}(q^{-dm};q^d)_k}{(q^d;q^d)_k}.
	\end{align*}
	For the inner sum over $k$, we require the $q$-binomial theorem~\cite[eq.~(II.3)]{GR2004}:
	\begin{align*}
		\sum_{n\ge 0} \frac{z^n (a;q)_n}{(q;q)_n} = \frac{(az;q)_\infty}{(z;q)_\infty}.
	\end{align*}
	Therefore,
	\begin{align*}
		T_d(t,q) &= (-tq;q^d)_\infty \sum_{m\ge 0} \frac{t^{m}q^{d\binom{m}{2}+2m}}{(q^d;q^d)_{m} (-tq;q^d)_{m}} \frac{(-tq;q^d)_\infty}{(-tq^{dm+1};q^d)_\infty}\\
		&= (-tq;q^d)_\infty \sum_{m\ge 0} \frac{t^{m}q^{d\binom{m}{2}+2m}}{(q^d;q^d)_{m}},
	\end{align*}
	which gives the desired expression by applying Euler's second $q$-exponential sum once more.
\end{proof}

Combining \eqref{eq:F-T} and \eqref{eq:P}, we have the following explicit series inequality.

\begin{corollary}
	For $d\ge 4$,
	\begin{align}\label{eq:F_lower}
		F_d(q) \succeq (-q^{d+1};q^d)_\infty (-q^{d+2};q^d)_\infty \left((1+q)(1+q^2)+\frac{q^4+\cdots+q^d}{1-q^d}\right).
	\end{align}
\end{corollary}

\section{An upper bound for $G_d(q)$}

The next task is to determine an upper bound for $G_d(q)$ as follows.

\begin{lemma}\label{le:G_upper}
	For $d\ge 4$,
	\begin{align}\label{eq:G_upper}
		G_d(q) \preceq (-q^{4d+1};q^d)_\infty (-q^{d+2};q^d)_\infty \frac{1+q^b}{1-q},
	\end{align}
	where $b:= \max\{2d+4,3d-2\}$.
\end{lemma}

Before proceeding with the proof of this lemma, we make a few useful observations. First, for $j\ge 1$, write
\begin{align*}
	a_j := \begin{cases}
		4dJ+d+2, & j=4J+1,\\
		4dJ+3d-2, & j=4J+2,\\
		4dJ+4d-1, & j=4J+3,\\
		4dJ+4d+1, & j=4J+4,
	\end{cases}
\end{align*}
so that together with $1$, the numbers $a_1 < a_2 < \cdots$ form the admissible parts for partitions counted by $Q_d^*(n)$. It follows that
\begin{align}
	G_d(q) = \frac{1}{1-q} \prod_{j\ge 1} \frac{1}{1-q^{a_j}}.
\end{align}
Now we need the formal identity
\begin{align*}
	\frac{1}{1-z} = \prod_{r\ge 0} (1+z^{2^r}),
\end{align*}
which comes from the uniqueness of binary expansion of natural numbers. Define the \emph{multiset}
\begin{align*}
	\{b_1,b_2,\ldots\} := \{2^r a_j\colon r\ge 0,\, j\ge 1\},
\end{align*}
with its elements $b_1\le b_2 \le \cdots$ sorted in weakly increasing order. Then
\begin{align}
	G_d(q) = \frac{1}{1-q} \prod_{j\ge 1} (1+q^{b_j}).
\end{align}

Next, we establish a general series inequality.

\begin{lemma}\label{le:uv}
	Let $u_1\le u_2 \le \cdots$ and $v_1\le v_2 \le \cdots$ be positive integers such that $u_j \le v_j$ for every $j\ge 1$ and that $u_j\to \infty$ as $j\to\infty$. Then
	\begin{align}
		\frac{1}{1-q} \prod_{j\ge 1} (1+q^{u_j}) \succeq \frac{1}{1-q} \prod_{j\ge 1} (1+q^{v_j}).
	\end{align}
\end{lemma}

\begin{proof}
	We have
	\begin{align*}
		\frac{1}{1-q} \prod_{j\ge 1} (1+q^{u_j}) - \frac{1}{1-q} \prod_{j\ge 1} (1+q^{v_j}) = \sum_{\substack{I \subset \mathbb{Z}_{>0}\\|I|<\infty}} \frac{q^{\sum_{i\in I}u_i}-q^{\sum_{i\in I}v_i}}{1-q}.
	\end{align*}
	For every such $I $, we always have $\sum_{i\in I}u_i \le \sum_{i\in I}v_i$ because $u_i\le v_i$ for all $i\in I$. Thus, each summand on the right-hand side of the above is a polynomial in $q$ with nonnegative coefficients, implying that the sum is a nonnegative series in $q$.
\end{proof}

The purpose of Lemma~\ref{le:uv} is straightforward: once we have shown the next family of relations in \eqref{eq:b_odd} and \eqref{eq:b_even}, it is immediate that
\begin{align*}
	G_d(q) \preceq (-q^{4d+1};q^d)_\infty (-q^{2d+2};q^d)_\infty \frac{(1+q^{d+2})(1+q^b)}{1-q},
\end{align*}
which is exactly the right-hand side of \eqref{eq:G_upper}, thereby proving the desired Lemma~\ref{le:G_upper}.

\begin{lemma}
	For $J\ge 1$, we have
	\begin{align}\label{eq:b_odd}
		b_{2J-1}\begin{cases}
			=d+2, & J=1,\\
			=\max\{2d+4,3d-2\}, & J=2,\\
			\ge (J+1)d+1, & J\ge 3,
		\end{cases}
	\end{align}
	and
	\begin{align}\label{eq:b_even}
		b_{2J} \ge (J+1)d+2.
	\end{align}
\end{lemma}

\begin{proof}
	The first three elements in the multiset $\{b_1,b_2,\ldots\}$ are $d+2$, followed by $2d+4$ and $3d-2$ in nondecreasing order. Hence, we have $b_1=d+2$ and $b_3=\max\{2d+4,3d-2\}$, and arrive at the two equalities in \eqref{eq:b_odd}.
	
	Now for real numbers $x\ge 0$, define
	\begin{align*}
		N(x) := \#\big\{j\ge 1\colon a_j \le x\big\}, \qquad\qquad S(x) := \#\big\{j\ge 1\colon b_j \le x\big\}.
	\end{align*}
	By definition,
	\begin{align*}
		S(x) = \sum_{r\ge 0} N\left(\frac{x}{2^r}\right).
	\end{align*}
	Note that for every $j\ge 1$, we have $jd < a_j < (j+1)d$ because $d\ge 4$. Thus,
	\begin{align*}
		N(x) \le \left\lfloor\frac{x}{d}\right\rfloor.
	\end{align*}
	Write
	\begin{align*}
		\Delta_r(x) := N\left(\frac{x}{2^r}\right) - \left\lfloor\frac{x}{2^r d}\right\rfloor \le 0.
	\end{align*}
	We then have
	\begin{align*}
		S(x) \le \sum_{r\ge 0} \left\lfloor\frac{x}{2^r d}\right\rfloor + \sum_{i\in I} \Delta_i(x),
	\end{align*}
	where $I$ could be any subset of $\mathbb{Z}_{\ge 0}$. In what follows, we write $K:= J+1$ for convenience.
	
	Assume first $K\ge 4$. We have, for any $I \subset \mathbb{Z}_{\ge 0}$,
	\begin{align*}
		S(Kd) \le \sum_{r\ge 0} \left\lfloor\frac{K}{2^r}\right\rfloor + \sum_{i\in I} \Delta_i(Kd) = 2K - s_2(K) + \sum_{i\in I} \Delta_i(Kd),
	\end{align*}
	where $s_2(K)$ counts the number of digits of value $1$ in the binary expansion of $K$. By the definition of $a_j$, we find that for all $m\ge 1$,
	\begin{align*}
		N(md) = m-1.
	\end{align*}
	Hence, it is always true that $\Delta_0(Kd)=-1$. Now we prove
	\begin{align*}
		S(Kd) \le 2K-4,
	\end{align*}
	by separating our analysis into the following cases:
	\begin{enumerate}[leftmargin=!, labelsep=5pt, labelwidth=\widthof{(ii.2)}, align=right, itemsep=2pt, topsep=2pt, parsep=2pt]
		\item[\textup{(i)}] If $s_2(K)\ge 3$, then we choose $I=\{0\}$.
		
		\item[\textup{(ii.1)}] If $s_2(K) = 2$ and $K$ is even, then we also have $\Delta_1(Kd) = -1$, and hence choose $I=\{0,1\}$.
		
		\item[\textup{(ii.2)}] If $s_2(K) = 2$ and $K$ is odd, then $K\ge 4$ must be of the form $2^n + 1$ for a certain $n\ge 2$. Now when $d=4$ and $n=2$ (so that $K=5$), we have $\left\lfloor\frac{K}{2^2}\right\rfloor = 1$, whereas $\frac{Kd}{2^2} = 5 < 6 = d+2 = a_1$ so that $N\left(\frac{Kd}{2^2}\right)=0$. Thus, in this situation, we have $\Delta_2(Kd) = -1$, and hence choose $I=\{0,2\}$. In all remaining situations, wherein either $d\ge 5$, or $d=4$ and $n\ge 3$, we have $\left\lfloor\frac{K}{2^{n-1}}\right\rfloor = 2$, whereas $a_1 = d+2 \le \frac{Kd}{2^{n-1}} = 2d + \frac{d}{2^{n-1}} < 3d-2 = a_2$ so that $N\left(\frac{Kd}{2^{n-1}}\right)=1$. Thus, we have $\Delta_{n-1}(Kd)=-1$, and hence choose $I=\{0,n-1\}$.
		
		\item[\textup{(iii)}] If $s_2(K) = 1$, then $K\ge 4$ must be of the form $2^n$ for a certain $n\ge 2$ so that $\Delta_1(Kd) = \Delta_2(Kd) = -1$. We then choose $I=\{0,1,2\}$.
	\end{enumerate}
	With $S(Kd) \le 2K-4$, we conclude that $b_{2K-3}\ge Kd+1$, thereby establishing the inequality in \eqref{eq:b_odd}.
	
	For $K=2$, we have $b_2 = \min\{2d+4,3d-2\}\ge 2d+2$ since $d\ge 4$. This confirms \eqref{eq:b_even} for $J=1$. Assume next $K\ge 3$. We have, for any $I \subset \mathbb{Z}_{\ge 0}$,
	\begin{align*}
		S(Kd+1) \le \sum_{r\ge 0} \left\lfloor\frac{Kd+1}{2^r d}\right\rfloor + \sum_{i\in I} \Delta_i(Kd+1) = 2K - s_2(K) + \sum_{i\in I} \Delta_i(Kd+1).
	\end{align*}
	Here we have used the fact that $\left\lfloor\frac{Kd+1}{2^r d}\right\rfloor = \left\lfloor\frac{K}{2^r}\right\rfloor$ because $\frac{1}{d} < 1$. Note that for all $m\ge 1$,
	\begin{align*}
		N(md+1) = \begin{cases}
			m-1, & 4\nmid m,\\
			m, & 4\mid m.
		\end{cases}
	\end{align*}
	Now we prove
	\begin{align*}
		S(Kd+1) \le 2K-3,
	\end{align*}
	again in the following cases:
	\begin{enumerate}[leftmargin=!, labelsep=5pt, labelwidth=\widthof{(ii.2)}, align=right, itemsep=2pt, topsep=2pt, parsep=2pt]
		\item[\textup{(i)}] If $s_2(K)\ge 3$, then we choose $I=\varnothing$.
		
		\item[\textup{(ii.1)}] If $s_2(K) = 2$ and $K$ is even, then we have $\left\lfloor\frac{Kd+1}{2d}\right\rfloor = \frac{K}{2}$, whereas $N\left(\frac{Kd+1}{2}\right) = N\left(\frac{Kd}{2}\right) = \frac{K}{2}-1$. Hence, $\Delta_1(Kd+1)=-1$ so that we choose $I=\{1\}$.
		
		\item[\textup{(ii.2)}] If $s_2(K) = 2$ and $K$ is odd, then we have $\Delta_0(Kd+1) = -1$ because $4\nmid K$, and hence choose $I=\{0\}$. 
		
		\item[\textup{(iii)}] If $s_2(K) = 1$, then $K\ge 3$ must be of the form $2^n$ for a certain $n\ge 2$ so that $\Delta_1(Kd+1) = \Delta_2(Kd+1) = -1$ by the same reasoning as that for the Case~(ii.1). We then choose $I=\{1,2\}$.
	\end{enumerate}
	With $S(Kd+1) \le 2K-3$, we conclude that $b_{2K-2}\ge Kd+2$, thereby establishing the inequality in \eqref{eq:b_even}.
\end{proof}

\section{Proof of Theorem~\ref{th:Andrews}}

Note that $(-q^{4d+1};q^d)_\infty (-q^{2d+2};q^d)_\infty$ is a series with nonnegative coefficients. Hence, it suffices to show that, with $b=\max\{2d+4,3d-2\}$,
\begin{align}\label{eq:inequality-key}
	\frac{(1+q^{d+2})(1+q^b)}{1-q}&\preceq (1+q^{d+1})(1+q^{d+2})(1+q^{2d+1})(1+q^{3d+1})\notag\\
	&\quad\times \left((1+q)(1+q^2)+\frac{q^4+\cdots+q^d}{1-q^d}\right).
\end{align}
Then by \eqref{eq:F_lower} and \eqref{eq:G_upper}, we arrive at the desired inequality $F_d(q) \succeq G_d(q)$ in \eqref{eq:Andrews-seires}, thereby confirming the conjecture of Andrews in Theorem~\ref{th:Andrews}.

Now we prove \eqref{eq:inequality-key}.

When $d=4$, we directly compute that
\begin{align*}
	\RHS\eqref{eq:inequality-key} - \LHS\eqref{eq:inequality-key} &= q^8 + q^9 + q^{13} + q^{14} + q^{15} + q^{16} + 2 q^{17} + 2 q^{21} + 2 q^{22}\\
	&\quad + q^{23} + q^{25} + q^{26} + q^{27} + q^{28} + q^{29} + 2 q^{30} + q^{31}\\
	&\quad + q^{34} + q^{35} + q^{36},
\end{align*}
which is clearly a polynomial with nonnegative coefficients.

For the moment, assume $d\ge 5$. Write
\begin{align*}
	\LHS\eqref{eq:inequality-key} = \sum_{n\ge 0} L_d(n)q^n, \qquad\qquad \RHS\eqref{eq:inequality-key} = \sum_{n\ge 0} R_d(n)q^n.
\end{align*}
We shall establish the following two families of inequalities.

\begin{lemma}\label{le:Ln}
	Let $k\ge 0$ and $0\le r < d$. We have
	\begin{align*}
		L_d(kd+r) \le \begin{cases}
			1, & k=0,\\
			1+\chi_{r\ge 2}, & k=1,\\
			2+\chi_{r\ge 4}, & k=2,\\
			3, & k=3,\\
			4, & k\ge 4,
		\end{cases}
	\end{align*}
	where for an event $E$, we define $\chi_E = 1$ if $E$ happens, and $\chi_E=0$ otherwise.
\end{lemma}

\begin{proof}
	By expanding the left-hand side of \eqref{eq:inequality-key}, we have
	\begin{align*}
		L_d(n) = 1 + \chi_{n\ge d+2} + \chi_{n\ge b} + \chi_{n\ge b+d+2},
	\end{align*}
	where we shall recall that $b=\max\{2d+4,3d-2\}$. The desired inequality then follows immediately.
\end{proof}

\begin{lemma}\label{le:Rn}
	Let $k\ge 0$ and $0\le r < d$. We have, for $k\ge 5$,
	\begin{align*}
		R_d(kd+r) \ge 4,
	\end{align*}
	and for $0\le k\le 4$, the coefficient $R_d(kd+r)$ is no smaller than the corresponding entry in the following table:
	\begin{align*}
		\begin{array}{r|rrrrrrr}
			\hline
			& r=0 & r=1 & r=2 & r=3 & r=4 & r=5 & r\ge 6\\
			\hline
			k=0 & 1 & 1 & 1 & 1 & 1 & 1 & 1\\
			k=1 & 1 & 1 & 2 & 2 & 3 & 3 & 3\\
			k=2 & 3 & 3 & 2 & 2 & 3 & 4 & 5\\
			k=3 & 3 & 4 & 4 & 4 & 4 & 6 & 7\\
			k=4 & 4 & 5 & 5 & 4 & 4 & 7 & 9\\
			\hline
		\end{array}
	\end{align*}
\end{lemma}

\begin{proof}
	Define two sets
	\begin{align*}
		\mathcal{A}_d &:= \big\{0,d+1,d+2,2d+1,2d+3,3d+1,3d+2,3d+3,\\
		&\quad\quad 4d+2,4d+3,4d+4,5d+2,5d+4,6d+3,6d+4,7d+5\big\},
	\end{align*}
	and
	\begin{align*}
		\mathcal{B}_d := \big\{0,1,\ldots,d\big\} \cup \left(\bigcup_{j\ge 1}\big\{jd+4,jd+5,\ldots,(j+1)d\big\}\right).
	\end{align*}
	By expanding the expressions in each of the two lines on the right-hand side of \eqref{eq:inequality-key}, we have
	\begin{align*}
		R_d(n) = \sum_{\substack{n_1\in \mathcal{A}_d\\n_2 \in \mathcal{B}_d\\ n_1+n_2=n}} 1.
	\end{align*}
	
	When $0\le k\le 4$, we can check the lower bounds for $R_d(kd+r)$ individually with no difficulty. Here the details shall be omitted. Instead, we illustrate with two examples. If $k=2$ and $r\ge 6$, we may at least choose $n_1\in \mathcal{A}_d$ to be any among $0$, $d+1$, $d+2$, $2d+1$, and $2d+3$, thereby giving that $R_d(2d+r)\ge 5$ when $r\ge 6$. If $k=4$ and $r=3$, we may at least choose $n_1\in \mathcal{A}_d$ to be any among $2d+3$, $3d+3$, $4d+2$, and $4d+3$, thereby giving that $R_d(4d+3)\ge 4$.
	
	Now it remains to consider the case where $k\ge 5$. We have six cases, five of which can be simply summarized in the following table:
	\begin{align*}
		\begin{array}{c|c}
			\hline
			& \makecell[c]{\text{Possible $n_1\in \mathcal{A}_d$}\\\text{(not necessarily complete)}}\\
			\hline
			r=0 & 0, d+1, 2d+1, 3d+1\\
			r=1 & d+1, d+2, 2d+1, 3d+1, 3d+2, 4d+2\\
			r=2 & d+2, 2d+3, 3d+2, 3d+3, 4d+2, 4d+3\\
			r=3 & 2d+3, 3d+3, 4d+3, 4d+4\\
			r\ge 5 & 0, d+1, 2d+1, 3d+1\\
			\hline
		\end{array}
	\end{align*}
	For the last case, where $r=4$, we may at least choose $n_1\in \mathcal{A}_d$ to be any among $0$, $4d+4$ and $5d+4$. If $k=5$, we may additionally choose $n_1\in \mathcal{A}_d$ to be $5d+2$; if $k\ge 6$, we may additionally choose $n_1\in \mathcal{A}_d$ to be $6d+4$. Putting these arguments together, we therefore have the desired lower bound $R_d(kd+r) \ge 4$ when $k\ge 5$.
\end{proof}

Combining Lemmas~\ref{le:Ln} and \ref{le:Rn}, we see that
\begin{align*}
	 L_d(n) \le R_d(n)
\end{align*}
for all $n\ge 0$. This gives the claimed series inequality \eqref{eq:inequality-key}.

\subsection*{Acknowledgements}

Shane Chern was supported by the Austrian Science Fund (grant no.~10.55776/F1002).

%
%
%

\bibliographystyle{amsplain}

\end{document}